\documentclass[11pt,twoside,reqno]{amsart}

\usepackage{amsthm, amsmath, amscd, amssymb,centernot}
\usepackage[left=2cm,top=2.5cm,bottom=3cm,right=2cm]{geometry}
\usepackage{mathtools}
\usepackage{tikz-cd}

\usepackage{xcolor} % Required for specifying customized colours 
\colorlet{mdtRed}{red!50!black}
\definecolor{dblue}{rgb}{0,0,.6}
\usepackage[colorlinks]{hyperref}
\hypersetup{linkcolor=blue,citecolor=dblue,filecolor=dullmagenta,urlcolor=mdtRed}
\usepackage[capitalise]{cleveref}

\newcommand{\mb}{\mathbb}

\newcommand{\GL}{{\rm GL}_N(\mb C)}
\newcommand{\SL}{{\rm SL}_N(\mb C)}
\newcommand{\PGL}{{\rm PGL}_N(\mb C)}
\newcommand{\SLL}{{\rm SL}_2(\mb C)}
\newcommand{\GLL}{{\rm GL}_2(\mb C)}
\newcommand{\tr}{{\rm tr }}

\theoremstyle{plain}
\numberwithin{equation}{section}
\newtheorem{theorem}{Theorem}[section]
\newtheorem*{theorem*}{Theorem}
\newtheorem{proposition}[theorem]{Proposition}
\newtheorem{lemma}[theorem]{Lemma}
\newtheorem{corollary}[theorem]{Corollary}

\theoremstyle{definition}
\newtheorem{definition}[theorem]{Definition}

\newtheorem{remark}[theorem]{Remark}
\newtheorem{example}[theorem]{Example}

\title[Word map with a single constant]{Dominance and surjectivity of \\word maps with a single constant}

\author[C. J. Jacob]{Cyril J. Jacob} 
	\address{Department of Mathematics, Indian Institute of Technology Bombay, Powai, Mumbai 
	400076, Maharashtra, India}
	\email{cyriljjacob@iitb.ac.in} 

    \author[S. Rani]{Shilpa Rani}
 \address{Department of Mathematics, SRM University AP, Amaravati 522 240, Andhra Pradesh, India}
 \email{shilpa\_rani@srmap.edu.in}
    
\date{\today}

\begin{document}

    \begin{abstract}
    We study the dominance and surjectivity of  word maps with a single constant,  $wAv$, on ${\rm GL}_N(\mb C)$ and ${\rm SL}_N(\mb C)$. For ${\rm GL}_N(\mb C)$, we characterize dominance in terms of the sums of exponents of the variables in $w$ and $v$. For ${\rm SL}_2(\mb C)$, we prove that $wAv$ is dominant if and only if $wv$ is a non-trivial word. Both characterizations hold for every choice of the constant $A$. We  give several  sufficient conditions for surjectivity. In particular, we study the word map with constant $X\mapsto X^nAX^m$, and we give a characterization of when these maps are surjective for all $A\in {\rm GL}_2(\mathbb C)$. We obtain the corresponding characterization on ${\rm SL}_2(\mathbb C)$.
\end{abstract}
     
\maketitle
	\section{Introduction}
    Throughout this article, we work over the field of complex numbers $\mb C$.
       Here, we study a variant of word maps known as word maps with constants. We begin by defining word maps.
    \begin{definition}
        Let $F_k$ denote the free group generated by $k$ variables, say $x_1,\dots,x_k$. The elements $w$ of $F_k$ are called \textit{words}.
        Let $G$ be a group. Every word $w$ in $k$ variables induces a map
        $$w: G^k \to G \qquad (g_1,\dots,g_k)\mapsto w(g_1,\dots,g_k).$$
        This map is called the \textit{word map induced by the word $w$}.
    \end{definition}

    Note that we abuse notation by using $w$ for both the word and the word map induced by $w$. We are mainly concerned with the case when $G$ is an algebraic group, in which case $w$ is a morphism of varieties. 
    
    The study of word maps has its origins in the study of the commutator map defined by $x_1x_2x_1^{-1}x_2^{-1}$ and power maps given by $x_1^n$ for $n\ge 2$ (see \cite{PC1}, \cite{PC2}, \cite{OO}, \cite{RCT}, \cite{RS}). Many authors have studied the dominance and surjectivity of these word maps on different algebraic groups. A. Borel  settled the question of dominance for connected semisimple algebraic groups by showing that every non-trivial word map on such a group is dominant (see \cite{AB}). His proof first establishes dominance for ${\rm SL}_N(\mb C)$ for all $N\ge 2$ and then deduces the general case. This reduction makes $\SL$ an important algebraic group to study.

    The study of word maps has been extended to a new collection of maps called word maps with constants.
    \begin{definition}
        Let $G$ be a group and $a_1,\dots,a_n \in G$. Let $w_1,\dots,w_{n+1}$ be $n+1$ words in $F_k$. Then the \textit{word map with constants} $a_1,\dots,a_n$ defined by $w_1,\dots,w_{n+1}$ is given by
        $$(g_1,\dots,g_k)\mapsto w_1(g_1,\dots,g_k)a_1w_2(g_1,\dots,g_k)a_2\dots w_n(g_1,\dots,g_k)a_nw_{n+1}(g_1,\dots,g_k).$$
    \end{definition}
    Constants in the center of $G$ can be moved to the end of this expression and contribute only a translation. Thus, while studying dominance and surjectivity, people often assume $a_i\notin Z(G)$.

      Unlike ordinary non-trivial word maps on connected semisimple algebraic groups, word maps with constants need not be dominant. For example, in any group $G$, the image of $X\mapsto XAX^{-1}$ is contained in the conjugacy class of $A$ in $G$. This motivates the study of conditions under which word maps with constants are dominant.
      
    For a connected simple algebraic group $G$, Gordeev, Kunyavskii and Plotkin proved that if $w_2,\dots,w_n\ne 1$ and $\prod_{i=1}^{n+1}w_i\ne 1$ in $F_k$, then the word map with constants defined by $w_1,\dots,w_{n+1}$ is dominant for a general $(a_1,\dots,a_n)\in G^n$ (see \cite{G16,G18}). Here general means that the tuple belongs to a suitable non-empty Zariski open subset of $G^n$.

    Motivated by this class of maps, in this article we study word maps with a single constant $A\in G$ defined by two words $w,v\in F_k$. We denote such a map by $wAv$. In particular, we study these maps on $\GL$ and $\SL$. While the result of Gordeev, Kunyavskii and Plotkin establishes dominance for a general choice of constants, we seek conditions for dominance and surjectivity that hold for every choice of a single constant.

    As an initial step, we prove the following result characterizing the dominance of the word map with a single constant $wAv$ on $\GL$ for all $A\in \GL$.
    \begin{theorem}[see \cref{THM A}]
        Let $G={\rm GL}_N(\mb C)$. Let $wAv$ denote the word map with constant $A\in G$ defined by words $w,v$ in the free group $F_k$ with generators $x_1,\dots,x_k$.
        Let $n_i,m_i$ denote the sum of exponents of $x_i$ in $w,v$ respectively.   

        Then $wAv$ is dominant if and only if $n_i+m_i\ne 0$ for some $1\le i\le k$.
    \end{theorem}
    We first prove the result in one variable, that is, for the map $X\mapsto X^nAX^m$. When $n+m\ne 0$, we show that the differential is invertible at a suitable point and use the inverse function theorem to obtain a non-empty open subset in the complex analytic topology contained in the image. This implies dominance. We then deduce the above theorem.

        This characterization gives a sufficient criterion for the dominance of the word map with a single constant $wAv$ for all $A\in \SL$ and $w,v\in F_k$. However, this criterion is not necessary. For example, the map $[x_1,x_2]A: (\SL)^2\to \SL$ is dominant but does not satisfy the criterion. In this direction, we prove the following result giving a characterization for $\SL$ when $N=2$. 
    \begin{proposition}[see \cref{SL2 iff}]
    Let $G={\rm SL}_2(\mb C)$, let $A\in G$, and let $w,v\in F_k$. Then the word map with a single constant $wAv$ is dominant if and only if $wv\ne 1$ in $F_k$.
    \end{proposition}
        To prove this result, we first use the upper semi-continuity of the local fiber dimension to establish the lower semi-continuity of the dimension of the image as the constant varies. For the case $\tr A\ne \pm 2$, we use \cite[Proposition 2.2]{B16} together with a dimension argument for the fibers to establish dominance. We then use invariance under conjugation and lower semi-continuity to deduce dominance in the remaining cases.

        Regarding the surjectivity of word maps with a single constant, in the last section we give several sufficient criteria. Then we restrict our attention to word maps of the form $X\mapsto X^nAX^m$ when $N=2$. We provide the following characterization of surjectivity for all $A\in \GLL$.
    \begin{theorem}[see \cref{thm mn}]
    Let $m,n\in\mb Z$ be not both zero, and let
    $d=\gcd(|m|,|n|)$. For $A\in\GLL$, define
    $$W_{nAm}:\GLL\to\GLL,\qquad X\mapsto X^nAX^m.$$
    Then $W_{nAm}$ is surjective for every $A\in\GLL$
    if and only if
    $$mn=0\qquad\text{or}\qquad |m+n|>d.$$
        The same holds for $\SLL$ if $n+m$ is odd (see \cref{thm:mn0 SL2}).
    \end{theorem}
    To prove surjectivity on ${\rm GL}_2(\mb C)$, we fix an arbitrary $B\in {\rm GL}_2(\mb C)$ and prove that $B$ belongs to the image by considering two different cases: the pair $(A,B)$ is reducible or irreducible. In the reducible case, that is, there exists a common eigenvector for both $A$ and $B$, we triangulate both matrices simultaneously and construct an upper triangular matrix as a solution. In the irreducible case, we use suitably normalized Chebyshev polynomials and the determination of irreducible pairs by their trace invariants. Using these results for $k=1$, we obtain sufficient criteria for the surjectivity of general word maps $wAv$, valid for every constant $A$ and any number of variables $k$.

        We organize the article as follows: Section 2 discusses some preliminaries and general results regarding word maps with a single constant. Section 3 deals with dominance, and Section 4 with surjectivity.

        \subsection*{Acknowledgment}
            The authors thank Anirban Bose and Saikat Panja for reading the manuscript and for their suggestions and comments. The second author is supported by the Council of Scientific and Industrial Research (CSIR), Government of India, through a Junior Research Fellowship 
  (file No.: 09/1354(24185)/2025-EMR-I).
        
        \subsection*{AI disclosure} The authors acknowledge the use of ChatGPT for assistance with literature discovery, the exploration of ideas, and language editing. The authors assume full responsibility for the mathematical content, arguments, and claims presented in this work.

        \section{Preliminaries and some general results}

    In this section, we recall a few preliminaries and prove some general results for a better understanding of the article.  Recall that $wAv:G^k \to G$ denotes the map $(g_1,\dots,g_k)\mapsto w(g_1,\dots,g_k)Av(g_1,\dots,g_k)$ where $w,v$ are two words in $k$ variables, that is, $w,v\in F_k$.

    \begin{lemma}\label{lem:surjective map}
        Let $\phi:G\to G'$ be a surjective morphism of algebraic groups. Let $wAv:G^k\to G$ and $w\phi(A)v:(G')^k\to G'$ be the word maps defined by the same words, with constants $A$ and $\phi(A)$, respectively. Then:
        \begin{enumerate}
            \item $wAv$ is dominant $\implies$ $w\phi(A)v$ is dominant.
            \item $wAv$ is surjective $\implies$ $w\phi(A)v$ is surjective.
        \end{enumerate}
    \end{lemma}
    \begin{proof}
        Since $\phi$ is a group homomorphism, we have
        $\phi\circ (wAv)=(w\phi(A)v)\circ\phi^k,$
        where $\phi^k(g_1,\dots,g_k)=(\phi(g_1),\dots,\phi(g_k))$. As $\phi^k$ is surjective,
        ${\rm Im}(w\phi(A)v)=\phi({\rm Im}(wAv)).$
        Both statements now follow from the continuity and surjectivity of $\phi$.
    \end{proof}

        \begin{proposition}\label{prop:conjugation}
        Let $wAv$ denote the word map with a single constant $A$, defined by words $w,v\in F_k$. Then for every $B\in G$,
        $${\rm Im}(wB^{-1}ABv)=B^{-1}{\rm Im}(wAv)B.$$
        Hence $wAv$ is surjective if and only if $wB^{-1}ABv$ is surjective. If $G$ is an algebraic group, the same holds for dominance.
    \end{proposition}
    \begin{proof}
        Let $X=(X_1,\dots,X_k)\in G^k$ and let
        $B^{-1}XB=(B^{-1}X_1B,\dots,B^{-1}X_kB).$
        Since word maps are compatible with conjugation, we have
        \begin{equation}\label{eqn:1}
            wB^{-1}ABv(B^{-1}XB)= w(B^{-1}XB)B^{-1}ABv(B^{-1}XB)
            =B^{-1}w(X)Av(X)B.
        \end{equation}
        As $X\mapsto B^{-1}XB$ is a bijection of $G^k$, this gives
        $${\rm Im}(wB^{-1}ABv)=B^{-1}{\rm Im}(wAv)B.$$
        The surjectivity statement follows because conjugation is a bijection. If $G$ is an algebraic group, conjugation is an isomorphism of varieties, so it also preserves dominance.
    \end{proof}

    \begin{lemma}{\rm (}\cite[Th\'eor\`eme 13.1.3]{EGAIV3},\cite[Lemma 29.29.4]{Stacks-project}{\rm )}\label{lem: fiber dim}
         Let $f:X\to S$ be a morphism of schemes. Let $n\ge 0$. Assume f is locally of finite type. The set
        $$U_n=\{x\in X | \dim_x X_{f(x)}\le n\}$$
        is open in X.
    \end{lemma}
   The next two results help us understand the dimension of the closure of the image of a word map.
\begin{proposition}\label{prop:lowersemi}
Let $X,Y,S$ be irreducible varieties and let
$F:X\times S\longrightarrow Y$
be a morphism. For $s\in S$, let $F_s:X\to Y$ denote the map defined by $x\mapsto F(x,s)$.
Define $h:S\to\mb Z$ by
$$h(s)=\dim\overline{F_s(X)}.$$
Then the function $h$ is lower semi-continuous in the Zariski topology.
\end{proposition}

\begin{proof}
Define a morphism
$$\Phi:X\times S\longrightarrow Y\times S,
\qquad
(x,s)\mapsto(F(x,s),s).$$
It is easy to see that
$$\Phi^{-1}\left(\Phi(x,s)\right)
=\Phi^{-1}\left(F(x,s),s\right)
=F_s^{-1}(F_s(x))\times\{s\}.$$
That is, the fiber of $\Phi$ through $(x,s)$ is naturally isomorphic to the fiber of $F_s$ through $x$.

Now, for $(x,s)\in X\times S$, define
$$\delta(x,s)=
\dim_{(x,s)}\Phi^{-1}\left(\Phi(x,s)\right)=\dim_x F_s^{-1}(F_s(x)).$$
By \cref{lem: fiber dim}, the function
$(x,s)\mapsto\delta(x,s)$
is upper semi-continuous. That is, for every integer $m$, the set
$$U_m=\{(x,s)\in X\times S:\delta(x,s)<m\}$$
is Zariski open in $X\times S$.

Let $p:X\times S\to S$ be the second projection. It is known that $p$ is an open morphism. We claim that the map $e:S\to\mb Z$ defined by
$$e(s)=\min_{x\in X}\delta(x,s)$$
is upper semi-continuous. Consider the set
$$V_m=\{s\in S:e(s)<m\}$$
for any integer $m$. We need to show that $V_m$ is open. By the definition of $e$, we have $e(s)<m$ if and only if $\delta(x,s)<m$ for some $x\in X$. Hence,
$V_m=p(U_m).$
We know that $U_m$ is open by the upper semi-continuity of $\delta$. Since $p$ is an open morphism, $p(U_m)$ is also open. Therefore, $e$ is upper semi-continuous.

Fix $s\in S$, and let
$Z_s=\overline{F_s(X)}.$
Clearly the map $F_s:X\to Z_s$ is dominant. By the fiber dimension theorem, as in \cite[Chapter II, Exercise 3.22]{H77}, the local dimension of every fiber is at least $\dim X-\dim Z_s$, with equality on a non-empty open subset of $X$. Consequently,
$$e(s)=\dim X-\dim Z_s.$$
Thus,
$$h(s)=\dim Z_s=\dim X-e(s).$$
Since $e$ is upper semi-continuous, the function $h$ is lower semi-continuous.
\end{proof}

\begin{corollary}\label{cor:lowersemi}
Let $G$ be a connected algebraic group.
Let $wAv$ denote a word map with a single constant $A\in G$ defined by words $w,v\in F_k$.
Then the function
$$A\mapsto\dim\overline{{\rm Im}wAv}$$
is lower semi-continuous in the Zariski topology.
\end{corollary}

\begin{proof}
Since $G$ is an algebraic group, the multiplication and inversion maps are morphisms. Therefore, the word maps
$$w:G^k\longrightarrow G
\qquad\text{and}\qquad
v:G^k\longrightarrow G$$
are morphisms. It follows that the map
$$F:G^k\times G\longrightarrow G,
\qquad
((X_1,\ldots,X_k),A)\mapsto
w(X_1,\ldots,X_k)Av(X_1,\ldots,X_k)$$
is a morphism.

For each $A\in G$, fixing the second coordinate gives the map
$$F_A:G^k\to G,
\qquad
F_A(X_1,\ldots,X_k)=(wAv)(X_1,\ldots,X_k).$$
Since $G$ is connected, both $G$ and $G^k$ are irreducible. Hence, by \cref{prop:lowersemi}, the function
$A\mapsto\dim\overline{F_A(G^k)}$
is lower semi-continuous. Since $F_A=wAv$, we conclude that the function
$$A\mapsto\dim\overline{{\rm Im}wAv}$$
is lower semi-continuous.
\end{proof}

    In this article, rather than an arbitrary single constant word $wAv$, we sometime restrict our attention to study of  the following type of word maps with single constants as well. 
    Instead of arbitrary words $w,v$ for ${\bf n}=(n_1,\dots n_k)$ and ${\bf m}=(m_1,\dots,m_k)$, where ${\bf n,m}\in \mb Z^k$, we consider the map
    $$W_{\textbf{n}A\textbf{m}}:G^k\to G$$ defined by
        $$(X_1,\dots,X_k)\mapsto X_1^{n_1}\dots X_k^{n_k}AX_1^{m_1}\dots X_k^{m_k}.$$

    \begin{proposition}\label{prop: d|m d|n}
    Let $G$ be a group.
    Consider  $W_{\textbf{n}A\textbf{m}}:G^k\to G$ defined as above. Assume that $X\mapsto X^d$ is surjective on $G$ for every nonzero integer $d$. Let $d_i\ne0$ divide both $n_i$ and $m_i$. Define $p_i=\frac{n_i}{d_i}$ and $q_i=\frac{m_i}{d_i}$. Then for ${\bf p}=(p_1,\dots,p_k)$ and ${\bf q}=(q_1,\dots,q_k)$ we have
       $${\rm Im} (W_{\textbf{n}A\textbf{m}})={\rm Im} (W_{\textbf{p}A\textbf{q}})$$
    \end{proposition}
    \begin{proof}
        Let ${\bf d}=(d_1,\dots,d_k).$
        Then consider the map $$P_{\bf d}:G^k \to G^k$$
        defined by $$(X_1,\dots ,X_k)\mapsto (X_1^{d_1},\dots, X_k^{d_k})$$
        By hypothesis, each coordinate power map is surjective; hence $P_d$ is surjective. 
    
        We have
        $W_{\textbf{n}A\textbf{m}}= W_{\textbf{p}A\textbf{q}}\circ P_{\bf d}$. Since the power map $P_{\bf d}$ is surjective, we can easily see that
        ${\rm Im} (W_{\textbf{n}A\textbf{m}})={\rm Im} (W_{\textbf{p}A\textbf{q}}).$
    \end{proof}

    For the analysis of word maps on $\GL$, we require some properties of the derivatives of functions on $\GL$. For that, we
    define the matrix $E_{ij}$ by $(E_{ij})_{rs}=\delta_{ir}\delta_{js},
$ where $\delta_{rs}$ is the Kronecker-delta function.
    We state a theorem concerning the derivative of power maps on $\GL$.
    \begin{theorem}\cite[Theorem 3.11]{H08}\label{diff}
        let $k$ be an integer and define the power map $P_k: \GL \to \GL$ by
        $$X \mapsto X^k$$
        Then
        \begin{equation}
        (dP_k)_D(E_{ij}) = b_k(t_i,t_j)\,E_{ij}
        \end{equation}
        The point at which we differentiate is
        $$D={\rm diag}(t_1,\ldots,t_N),\qquad t_1,\ldots,t_N\in\mathbb C^\ast,$$
    where  
    $$b_k(u,v)=\begin{cases}
    \displaystyle\frac{u^k-v^k}{u-v},
    & u\ne v,\\
    ku^{k-1},
    & u=v,
    \end{cases}
    \qquad u,v\in\mathbb C^\ast.$$
    \end{theorem}

    \section{Dominance of word maps with single constant}
    In this section, we discuss the dominance of word maps with a single constant on $\GL$ and $\SL$. In particular, we also discuss the case of $\SLL$.

    The following theorem gives a characterization for a word map with single constant on $\GL$ to be dominant.
    \begin{theorem}\label{Thm: G to G}
        Let $G=\GL$. Let $wAv: G \to G$ denote a word map with single constant $A\in G$ defined by
        $$X\mapsto X^nAX^m.$$
        Then $wAv$ is dominant if and only if $n+m\ne 0$.
    \end{theorem}
    \begin{proof}
        Suppose $n+m=0$, then we show that the map $wAv$ is not dominant. Clearly
        $$\det (wAv)(X)= \det A ~(\det X)^{n+m}=\det A$$
        Hence $${\rm Im}(wAv)\subset \left\{Y\in G\middle| \det Y=\det A\right\}$$
        But the latter set is a proper Zariski closed subset of  $G$. Hence $wAv$ is not dominant.
        
        Conversely, suppose that $n+m\ne 0.$
        It is known that every complex matrix is triangularizable. By \cref{prop:conjugation}, we have seen that the dominance is invariant under conjugation. Hence we can assume $A=(a_{ij})$ is upper triangular. Let $\alpha_i=a_{ii}$, and note that all $\alpha_i$ are non-zero.

        Since $A$ is a fixed matrix, we can differentiate $X^nAX^m$ at a diagonal matrix $D={\rm diag}[t_1,\dots,t_N]$, and using the product rule and \cref{diff}, we get,
        $$(dwAv)_D(H)=(dP_n)_D(H)AD^m+D^nA(dP_m)_D(H).$$
        Now, for $H=E_{ij}$,
        $$(dwAv)_D(E_{ij})=b_n(t_i,t_j)E_{ij}AD^m+D^nAb_m(t_i,t_j)E_{ij}.$$
        Recall that
        $$E_{ij}A=\sum_{l =1}^{N}a_{jl }E_{il },\qquad
        AE_{ij}=\sum_{h=1}^{N}a_{hi}E_{hj}.$$
        Since $A$ is upper triangular,
        $$a_{jl }=0\quad\text{if }l <j, \qquad a_{hi}=0\quad\text{if }h>i.$$
        Multiplying by the diagonal powers of $D$ therefore gives
        $$E_{ij}AD^m=\sum_{l \ge j}a_{jl }t_l ^mE_{il },\qquad
        D^nAE_{ij}=\sum_{h\le i}t_h^na_{hi}E_{hj}.$$

        Let
        \begin{equation}
            Q_{ij}=\alpha_jt_j^m b_n(t_i,t_j)+\alpha_it_i^n b_m(t_i,t_j).
        \end{equation}
        We can see
        $$(dwAv)_D(E_{ij})=Q_{ij}E_{ij}+\sum_{l >j} b_n(t_i,t_j)a_{jl }t_l ^m E_{il }+\sum_{h<i} b_m(t_i,t_j)t_h^n a_{hi}E_{hj}.$$
        All other terms than $Q_{ij}E_{ij}$ have strictly larger column minus row index
        than $j-i$. Indeed, $l >j \implies l -i>j-i,$ and $h<i \implies j-h>j-i.$

        Order the matrix-unit basis $\{E_{ij}\}_{i,j=1}^{N}$
        by increasing value of $j-i$, using any order among equal
        values. Then the matrix of $(dwAv)_D$ is triangular with diagonal entries $\{Q_{ij}\}.$ Hence
        \begin{equation}
            \det(dwAv)_D=\prod_{i,j=1}^{N}Q_{ij}.
        \end{equation}

        For $i=j$, use
        $b_k(t_i,t_i)=kt_i^{k-1}$
        to obtain
        $$Q_{ii}=\alpha_i t_i^m\left(nt_i^{n-1}\right)+\alpha_i t_i^n\left(mt_i^{m-1}\right)
        =(n+m)\alpha_i t_i^{n+m-1}.$$
        This is nonzero because $n+m\ne0$, $\alpha_i\ne0$,
        $t_i\ne0$, and the ground field is $\mathbb C$.

        For $i\ne j$, put $z=\frac{t_i}{t_j}.$
        Then
        $$b_n(t_i,t_j)=t_j^{n-1}\frac{z^n-1}{z-1},\qquad b_m(t_i,t_j)=t_j^{m-1}\frac{z^m-1}{z-1}.$$
        These are Laurent polynomials.

        Substituting into $Q_{ij}$ gives
        \begin{equation}
            \begin{split}
                Q_{ij}
                &=\alpha_jt_j^{n+m-1}\frac{z^n-1}{z-1}+\alpha_i z^nt_j^{n+m-1}\frac{z^m-1}{z-1}\\
                &=t_j^{n+m-1}\frac{\alpha_j(z^n-1)+\alpha_i z^n(z^m-1)}{z-1}\\
                &=t_j^{n+m-1}\frac{\alpha_i z^{n+m}+(\alpha_j-\alpha_i)z^n-\alpha_j}{z-1}.
            \end{split}
        \end{equation}

        Define $$R_{ij}(z)=\alpha_i z^{n+m}+(\alpha_j-\alpha_i)z^n-\alpha_j.$$
        Since $R_{ij}(1)=0$, the quotient $\frac{R_{ij}(z)}{z-1}$ belongs to the Laurent polynomial ring $\mathbb C[z,z^{-1}]$.

        We now show that $R_{ij}$ is not identically zero.
        \begin{itemize}
            \item If $n\ne0$ and $m\ne0$, then the three integers
            $n+m, n, 0$ are distinct. The coefficient of $z^{n+m}$ is $\alpha_i\ne0$, and the coefficient of $z^0$ is $-\alpha_j\ne0$. Since distinct Laurent monomials are linearly independent, $R_{ij}$ is nonzero.

            \item If $n=0$, then $m\ne0$, and
            $$R_{ij}(z)=\alpha_i(z^m-1)\ne0.$$
    
            \item If $m=0$, then $n\ne0$, and
            $$R_{ij}(z)=\alpha_j(z^n-1)\ne0.$$
        \end{itemize}

        Since $\mathbb C[z,z^{-1}]$ is an integral domain, the quotient $R_{ij}(z)/(z-1)$ is also nonzero.

        For $i\ne j$, the substitution $$z\mapsto \frac{t_i}{t_j}$$ sends distinct powers $z^h$ to distinct Laurent monomials $t_i^h t_j^{-h}$.  Multiplication by the Laurent monomial $t_j^{n+m-1}$ also preserves non-zeroness. Thus each $Q_{ij}$ is a nonzero element of $\mathbb C[t_1^{\pm1},\ldots,t_N^{\pm1}].$

        The Laurent polynomial ring $\mathbb C[t_1^{\pm1},\ldots,t_N^{\pm1}]$ is an integral domain. Hence $$\Delta(t_1,\ldots,t_N):= \prod_{i,j=1}^{N}Q_{ij}$$ is a nonzero Laurent polynomial.

        Its non-vanishing locus in $(\mathbb C^\ast)^N$ is nonempty. 
        %Indeed, multiplying $\Delta$ by a suitable Laurent monomial gives a nonzero ordinary polynomial. If $\Delta$ vanished on all of $(\mathbb C^\ast)^N$, that polynomial would vanish on this Zariski-dense subset of $\mathbb C^N$, and hence would be the zero polynomial,  a contradiction.
        Choose $(t_1,\ldots,t_N)\in(\mathbb C^\ast)^N$ such that $\Delta(t_1,\ldots,t_N)\ne0.$ For the corresponding diagonal matrix $$D=\operatorname{diag}(t_1,\ldots,t_N),$$
        we have
        $$\det(dwAv)_D\ne0.$$

        The complex inverse function theorem implies that there exists an analytic non-empty open set $U\subset {\rm GL}_N(\mb C)$ and an analytic non-empty open set $V\subset {\rm GL}_N(\mb C)$ such that $(wAv)(U)=V$. Hence, image of $wAv$ contains the analytic open set $V$.
        Every non-empty analytic open set is Zariski dense. Therefore, $wAv$ is dominant.
    \end{proof}

        \begin{theorem} \label{THM A}
    Let $G={\rm GL}_N(\mb C)$. Let $wAv$ be a word map with single constant $A\in G$ defined by words $w,v$ in free group $F_k$ with generators $x_1,\dots x_k$.
       Let $n_i,m_i$ denote the sum of exponents of $x_i$ in $w,v$ respectively. 
       Then $wAv$ is dominant if and only if $n_i+m_i\ne 0$ for some $1 \le i \le k$.   
    \end{theorem}
    \begin{proof}
         Suppose $n_i+m_i\ne 0$ for some $i$. Then the map $G\to G$ defined by $X \mapsto X^{n_i}AX^{m_i}$ is dominant for all $A\in G$. The image of this map is precisely $\{(wAv)(I,\ldots,X_i,\ldots,I)~|~X_i\in G\}$. Since ${\rm Im}(wAv)(I,\dots,X_i,\dots I)$ is dense in $G$ by Theorem \ref{Thm: G to G}, we have ${\rm Im}(wAv)$ is also Zariski dense in $G$.

    Conversely, suppose $n_i+m_i=0$ for all $1 \le i \le k$.
    $$\det (wAv)(X)= \det A ~(\det X_1)^{n_1+m_1}\dots(\det X_k)^{n_k+m_k} =\det A$$
    Hence $${\rm Im}(wAv)\subset \left\{Y\in G\middle| \det Y=\det A\right\}$$
    But the latter set is a proper Zariski closed in $G$. Hence $wAv$ is not dominant.
    \end{proof}

    \begin{remark}
        For $G=\PGL$, from \cref{lem:surjective map}, we can see that  a word map $wAv$ with constant $A$ is dominant if $n_i+m_i\ne 0$ for some $i$. But the converse is not true.
    \end{remark}

    \begin{example}\label{ex:dominant}
    On $\SL$ all non-trivial words are dominant by Borel's theorem. But it may not be the case for word map with constants. For example, for $N\ge 2$, if we choose $w,v\in F_k$ such that $wv=1$, that is $v=w^{-1}$, then the image of map $wAv$ is contained in the conjugacy class of $A$. Thus $wAv$ is not dominant.
\end{example}
    \cref{THM A} for $\GL$ enables us to give a sufficient criterion for $\SL$ as follows.
 \begin{proposition}
       Let $G={\rm SL}_N(\mb C)$. Let $wAv$ be a word map with constant $A\in G$ defined by words $w,v$, and $n_i,m_i$ denote the sum of exponents of $x_i$ in $w,v$ respectively. Then $wAv$ is dominant if $n_i+m_i\ne 0$ for some $1 \le i \le k$.  
 \end{proposition}
 \begin{proof}
     By \cref{THM A}, the map $wAv: (GL_N(\mathbb{C}))^k \to GL_N(\mathbb{C})$ is dominant. 
     We can see that every matrix $X_i \in GL_N(\mathbb{C})$ can be written as
        \begin{center}
            $X_i=\lambda_i Y_i$, \quad \text{where } $Y_i\in \SL,$ and $\lambda_i\in\mathbb C^\ast$ satisfy $(\lambda_i)^N=\det(X_i).$
        \end{center}
     Since scalar matrices commute with every matrix, we get
     $$\begin{aligned}
(wAv)(X)&=w(X_1,\dots,X_k) A v(X_1,\dots X_k)\\
&=w(\lambda_1 Y_1,\dots,\lambda_k Y_k) A v(\lambda_1 Y_1,\dots,\lambda_k Y_k) \\
&=\prod_{i=1}^k \lambda_i^{n_i+m_i}(wAv)(Y_1,\dots,Y_k).
\end{aligned}
$$
Therefore, 
$$(wAv)((GL_N)^k)
=
\left\{\prod_{i=1}^k \lambda_i^{n_i+m_i}(wAv)(Y_1,\dots,Y_k):
\lambda_i\in\mathbb C^*,\ Y_i\in {\rm SL}_N(\mb C) \quad\forall 1\le i \le k\right\}.$$
In particular, the image on $\GL$ is obtained by allowing scalar multiples of the image on $\SL$.
We claim that if $wAv$ is dominant on $\GL$, $wAv$ is dominant on ${\rm SL}_N(\mb C)$.
Suppose, on the contrary, that the image $(wAv)((\SL)^k)$ is not dense in $\SL$.
Then its Zariski closure has dimension strictly less than $N^2-1=\dim~ \SL$. Multiplying by the one-dimensional scalar group gives a set of dimension at most 
$$\dim~\overline{(wAv)((\SL)^k)}+1<N^2.$$
This contradicts the dominance of $wAv$ on ${GL}_N(\mb C)$.
Thus, $wAv$ is a dominant map on $SL_N(\mathbb{C})$ when $n_i+m_i\ne 0$ for some $1\le i \le k$.
 \end{proof}
\begin{remark}
 The condition that $n_i+m_i\ne 0$ is not necessary. For example, the commutator word $x_1x_2x_1^{-1}x_2^{-1}$ is dominant on $\SL$ (by Borel's dominance theorem) and hence  the word map with a single constant $x_1x_2x_1^{-1}x_2^{-1} A$ is also dominant. But, here $m_1=m_2=n_1=n_2=0$.
  \end{remark}

    In view of the above remark, we characterize when a word map $wAv$ with a single constant is dominant on $\SLL$.

    \begin{theorem}\label{SL2 iff}
        Let $G=\SLL$, and let $w,v$ be words in $k$ variables. Then the word map $wAv$ with a single constant $A\in G$ is dominant if and only if $wv\ne 1$.
    \end{theorem}
    \begin{proof}
        By \cref{ex:dominant}, if $wAv$ is dominant, then $wv\ne 1$.

        Conversely, suppose $wv$ is a non-trivial word. Put $u=vw$. Since $vw=w^{-1}(wv)w$, the word $u$ is also non-trivial. We have
        \begin{equation}\label{eqn:fiber iff}
            (wAv)(X)=I \iff v(X)w(X)=A^{-1}.
        \end{equation}
        We divide the proof into three cases with respect to the trace of $A$.

        \noindent \textbf{Case 1: $\tr(A)\ne\pm 2$.}

        By \cite[Proposition 2.2]{B16}, $A^{-1}$ lies in the image of every non-trivial word map on $G$. In particular, it lies in the image of $u$.

        Let $Y$ denote the closure of the image of $wAv:G^k\to G$. By \eqref{eqn:fiber iff}, we have $I\in{\rm Im}(wAv)\subset Y$ and
        \begin{equation}\label{eqn:fiber equal}
            (wAv)^{-1}(I)=u^{-1}(A^{-1}).
        \end{equation}
        By \cite[Chapter II, Exercise 3.22]{H77}, every nonempty fiber of $wAv:G^k\to Y$ has dimension at least $3k-\dim Y$. Thus
        $\dim wAv^{-1}(I)\ge 3k-\dim Y.$
        Since $Y\subset G$, we have $\dim Y\le 3$. Therefore, if
        $\dim wAv^{-1}(I)\le 3k-3,$
        then $\dim Y=3$, and hence $Y=G$. By \eqref{eqn:fiber equal}, it is enough to show that
        $$\dim u^{-1}(A^{-1})\le 3k-3.$$

        Since $A^{-1}$ is regular semisimple, its centralizer is a maximal torus. Hence
        $\dim C_G(A^{-1})=1.$
        Thus its conjugacy class
        $$\mathcal O_{A^{-1}}=\left\{gA^{-1}g^{-1}\middle|~g\in G\right\}$$
        has dimension $3-1=2$. Further, a regular semisimple conjugacy class in $G$ is determined by its trace, so
        $$\mathcal O_{A^{-1}}
        =\left\{B\in G\middle|~\tr(B)=\tr(A^{-1})\right\}.$$

        Let $Z=u^{-1}(\mathcal O_{A^{-1}})$. Then
        $$Z=\left\{(X_1,\dots,X_k)\in G^k\middle|~
        \tr(u(X_1,\dots,X_k))=\tr(A^{-1})\right\}.$$
        Consider the regular function
        $$f:G^k\to\mb C,\qquad
        f(X_1,\dots,X_k)=\tr(u(X_1,\dots,X_k)).$$
        By Borel's dominance theorem, $u$ is dominant. Since the trace function on $G$ is nonconstant, $f$ is also nonconstant. Thus $Z$ is a nonempty proper closed subset of the irreducible variety $G^k$, and hence
        $$\dim Z\le 3k-1.$$

        Consider the restriction
        $u|_Z:Z\to\mathcal O_{A^{-1}}.$
        Word maps are compatible with conjugation:
        $$u(gX_1g^{-1},\dots,gX_kg^{-1})
        =g\,u(X_1,\dots,X_k)\,g^{-1}.$$
        Hence $Z$ is invariant under this action of $G$.

        Let $Z_1,\dots,Z_s$ be the irreducible components of $Z$. Each $Z_j$ is invariant under conjugation. Indeed, since $G$ and $Z_j$ are irreducible, the closure of the image of the action map
        $G\times Z_j\to Z$
        is irreducible and contains $Z_j$. By maximality of the irreducible component $Z_j$, this closure equals $Z_j$.

        Consequently, the image of each restriction
        $$u_j:=u|_{Z_j}:Z_j\to\mathcal O_{A^{-1}}$$
        is nonempty and invariant under conjugation. Since $\mathcal O_{A^{-1}}$ is a single conjugacy class, $u_j$ is surjective.

        Further, for every $B\in\mathcal O_{A^{-1}}$, choose $g\in G$ such that $B=gA^{-1}g^{-1}$.  Conjugation by $g$ gives an isomorphism
        $$Z_j\cap u^{-1}(A^{-1})\cong Z_j\cap u^{-1}(B).$$
        Thus all fibers of $u_j$ have the same dimension. By \cite[Chapter II, Exercise 3.22]{H77}, we obtain
        $$\dim\left(Z_j\cap u^{-1}(A^{-1})\right)
        =\dim Z_j-\dim\mathcal O_{A^{-1}}
        =\dim Z_j-2.$$

        Since $u^{-1}(A^{-1})\subset Z$, we have
        $$u^{-1}(A^{-1})
        =\bigcup_{j=1}^s\left(Z_j\cap u^{-1}(A^{-1})\right).$$
        Taking dimensions gives
        $$\dim u^{-1}(A^{-1})
        =\max_{1\le j\le s}(\dim Z_j-2)
        =\dim Z-2\le 3k-3.$$
        This proves the dominance of $wAv$ in this case.

        \noindent \textbf{Case 2: $\tr(A)=2$.}

        If $A=I$, then the map $wIv=wv$ is a non-trivial word map, so it is dominant by Borel's dominance theorem. The set
        $$S=\left\{A\in G\middle|~\tr(A)=2,\ A\ne I\right\}$$
        is a single conjugacy class. By \cref{prop:conjugation}, if $wAv$ is not dominant for some $A\in S$, then it is not dominant for any $A\in S$.

        Suppose this is the case. Consider the sequence
        $$A_n=\begin{bmatrix}
            1&1/n\\
            0&1
        \end{bmatrix},\qquad n\ge 1.$$
        Then $A_n\in S$ and $A_n\to I$. Since $wA_nv$ is not dominant, we have
        $$\dim\overline{{\rm Im}(wA_nv)}\le 2.$$
        By \cref{cor:lowersemi}, the set
        $$\left\{B\in G\middle|~
        \dim\overline{{\rm Im}(wBv)}\le 2\right\}$$
        is Zariski closed, and hence closed in the analytic topology. Since $A_n\to I$, it follows that
        $$\dim\overline{{\rm Im}(wIv)}\le 2,$$
        contradicting the dominance of $wIv$. Thus $wAv$ is dominant for every $A\in S$.

        \noindent \textbf{Case 3: $\tr(A)=-2$.}

        We have $w(-I)v=-(wv)$. By Borel's dominance theorem, $wv$ is dominant. Multiplication by $-I$ is an automorphism of $G$, so $w(-I)v$ is also dominant.

        The set
        $$S^-=\left\{A\in G\middle|~\tr(A)=-2,\ A\ne -I\right\}$$
        is a single conjugacy class. Consider the sequence
        $$A_n=\begin{bmatrix}
            -1&1/n\\
            0&-1
        \end{bmatrix},\qquad n\ge 1.$$
        Then $A_n\in S^-$ and $A_n\to -I$. By the same argument as in Case 2, the dominance of $w(-I)v$ implies that $wAv$ is dominant for every $A\in S^-$. This completes the proof.
    \end{proof}
    
\section{Surjectivity of word maps with a single constant}

In this section, we give some sufficient criteria for a word map with a single constant on $\GL$ to be surjective. These results also give surjectivity on $\PGL$ using \cref{lem:surjective map}. We then study the surjectivity of the map $X\mapsto X^nAX^m$ on $\GLL$.

\begin{proposition}\label{surjective}
    Let $G={\rm GL}_N(\mb C)$ and let $A\in G$. Let $w,v$ be two words in the free group $F_k$ with generators $x_1,\dots,x_k$. Consider the map
    $$wAv:G^k\to G$$
    defined by
    $$(X_1,\dots,X_k)\mapsto w(X_1,\dots,X_k)Av(X_1,\dots,X_k).$$

    Let $n_i,m_i$ denote the sum of exponents of $x_i$ in $w,v$ respectively. Write ${\bf m}=(m_1,\dots,m_k)$ and ${\bf n}=(n_1,\dots,n_k)$.
    Then $wAv$ is surjective if one of the following holds:
    \begin{enumerate}
        \item \label{S1} There exist distinct $i,j$ such that $n_im_j\ne n_jm_i$.
        \item \label{S2} $n_i=m_i\ne 0$ for some $i$.
    \end{enumerate}
\end{proposition}

\begin{proof}
    Suppose there exist distinct $i,j$ such that $n_im_j\ne n_jm_i$.
    Choose ${\bf a}=(a_1,\dots,a_k)$ defined by
    $$a_l=
    \begin{cases}
        n_j & \text{if }l=i,\\
        -n_i & \text{if }l=j,\\
        0 & \text{otherwise}.
    \end{cases}$$
    Then we have
    $${\bf n}\cdot{\bf a}=0
    \quad\text{and}\quad
    {\bf m}\cdot{\bf a}=n_jm_i-n_im_j=:q.$$
    By assumption, $q\ne 0$. Since powers of the same matrix commute, for any $F\in G$ we have
    $$w(F^{a_1},\dots,F^{a_k})=F^{{\bf n}\cdot{\bf a}}=I \quad
    \text{ and } \quad
    v(F^{a_1},\dots,F^{a_k})=F^{{\bf m}\cdot{\bf a}}=F^q.$$
    Therefore,
    $$(wAv)(F^{a_1},\dots,F^{a_k})=AF^q.$$

    Consider an arbitrary $B\in G$. Since every invertible complex matrix has a root of every positive integer order and $q\ne 0$, there exists $F\in G$ such that
    $F^q=A^{-1}B.$ For this $F$, we have $(wAv)(F^{a_1},\dots,F^{a_k})=B.$ Hence $wAv$ is surjective.

    Now suppose $n_i=m_i\ne 0$ for some $i$. Then we have
    $$(wAv)(I,\dots,X_i,\dots,I)=X_i^{n_i}AX_i^{n_i}.$$
    Consider an arbitrary $B\in G$. Choose $D\in G$ such that $D^2=AB$. Since $n_i\ne 0$, we may further choose $E\in G$ such that
    $$E^{n_i}=A^{-1}D.$$
    Then
    $$(wAv)(I,\dots,E,\dots,I)
    =E^{n_i}AE^{n_i}
    =(A^{-1}D)A(A^{-1}D)
    =A^{-1}D^2=B.$$
    Hence $wAv$ is surjective.
\end{proof}

\begin{proposition}
    Let $t,w$ be words in $x_1,\dots,x_r$ and $u,v$ be words in $x_{r+1},\dots,x_k$, where $1\le r<k$. Suppose
    $$tw,uv\notin F_k^{(1)}=[F_k,F_k].$$
    Then, for every $A\in\GL$, the word map $tuAvw$ is surjective on $\GL$.
\end{proposition}

\begin{proof}
    Let $B\in\GL$ be arbitrary. By \cref{THM A}, the maps $uAv$ and $t^{-1}Bw^{-1}$ are dominant. Indeed, $uv\notin F_k^{(1)}$ gives the required exponent sum condition for the first map. For the second map, the exponent sums are the negatives of those in $tw$, so the condition follows from $tw\notin F_k^{(1)}$.

    By \cite[Section 4.4]{H75}, the images of these maps contain non-empty Zariski open subsets $U$ and $V$ of $\GL$, respectively. Since $\GL$ is irreducible, we have
    $$U\cap V\ne\varnothing.$$
   Hence there exist $X\in(\GL)^r$ and $Y\in(\GL)^{k-r}$ such that
    $$u(Y)Av(Y)=t(X)^{-1}Bw(X)^{-1}.$$
    Therefore,
    $$t(X)u(Y)Av(Y)w(X)=B.$$
    Since the two sets of variables are disjoint, $(X,Y)$ gives a preimage of $B$. Thus $tuAvw$ is surjective.
\end{proof}

\begin{lemma}\label{lem: sur SL to GL}
    Let $N\ge 2$, $A\in\GL$, and let $wAv$, where $w,v\in F_k$.
    Write $A=aA'$, where $A'\in\SL$ and $a\in\mb C^\ast$ satisfies $a^N=\det A$.
    Let $n_i,m_i$ denote the sums of exponents of $x_i$ in $w,v$, respectively, and put $s_i=n_i+m_i$.

    Suppose $s_i\ne 0$ for some $i$. If $wA'v$ is surjective on $\SL$, then $wAv$ is surjective on $\GL$.
\end{lemma}

\begin{proof}
    Let $B\in\GL$. Write $B=bB'$, where $B'\in\SL$ and $b\in\mb C^\ast$ satisfies $b^N=\det B$.
    By surjectivity of $wA'v$, there exist $Y_1,\dots,Y_k\in\SL$ such that
    $$(wA'v)(Y_1,\dots,Y_k)=B'.$$

    Choose $i$ with $s_i\ne 0$ and $c\in\mb C^\ast$ such that $c^{s_i}=b/a$.
    Since scalar matrices commute with every matrix, we have
    \begin{align*}
        (wAv)(Y_1,\dots,cY_i,\dots,Y_k)
        &=ac^{n_i+m_i}(wA'v)(Y_1,\dots,Y_k)\\
        &=ac^{s_i}B'=bB'=B.
    \end{align*}
    All the chosen matrices belong to $\GL$. Hence $wAv$ is surjective.
\end{proof}

\begin{proposition}\label{prop 4.4}
    Let $N\ge 2$, $A\in\SL$, and let $wAv$, where $w,v\in F_k$.
    Let $n_i,m_i$ denote the sums of exponents of $x_i$ in $w,v$, respectively, and put $s_i=n_i+m_i$.
    Assume $\gcd(N,s_1,\dots,s_k)=1$.
    Then $wAv$ is surjective on $\GL$ if and only if it is surjective on $\SL$.
\end{proposition}

\begin{proof}
    Since $N\ge 2$, the gcd assumption implies that $s_i\ne 0$ for some $i$. Thus, by \cref{lem: sur SL to GL}, surjectivity on $\SL$ implies surjectivity on $\GL$.

    Conversely, suppose that $wAv$ is surjective on $\GL$. By the gcd assumption, there exist integers $c_1,\dots,c_k,C$ such that
    \begin{equation}\label{eqn:gcd=1}
        c_1s_1+\dots+c_ks_k+CN=1.
    \end{equation}
    Let $B\in\SL$. Choose $X_1,\dots,X_k\in\GL$ such that
    $$(wAv)(X_1,\dots,X_k)=B.$$
    Write $X_i=a_iY_i$, where $a_i\in\mb C^\ast$, $a_i^N=\det X_i$, and $Y_i\in\SL$.
     We obtain
    $$b(wAv)(Y_1,\dots,Y_k)=B,
    \qquad b=\prod_{i=1}^k a_i^{s_i}.$$
    Taking determinants gives $b^N=1$.

    Now put $Z_i=b^{c_i}Y_i$. Then $Z_i\in\SL$, since
    $$\det Z_i=b^{Nc_i}\det Y_i=1.$$
    Moreover, using \eqref{eqn:gcd=1}, we have
    \begin{align*}
        (wAv)(Z_1,\dots,Z_k)
        &=b^{\sum_{i=1}^k c_is_i}(wAv)(Y_1,\dots,Y_k)\\
        &=b^{\sum_{i=1}^k c_is_i-1}B\\
        &=b^{-CN}B=B.
    \end{align*}
    Hence $wAv$ is surjective on $\SL$.
\end{proof}

\subsection{Word Map $X^nAX^m$ with constant $A $ } 

    If $m=0$ and $n\ne0$, then $(wAv)(X)=X^nA.$
    For any $B\in\GL$, choose $X\in\GL$ such that $X^n=BA^{-1}.$ Such an $X$ exists since every nonzero integer power map on $\GL$ is surjective. Hence $(wAv)(X)=B$. The case $n=0$ and $m\ne0$ is similar.
    If $m=n=0$, then $(wAv)(X)=A$ for every $X$, so the map
    is not surjective. So we assume $mn\ne 0$.
\begin{proposition}\label{prop:AB have common eigen}
    Let $m,n$ be nonzero integers and let $A,B\in\GLL$
    have a common eigenvector. Suppose that one of the following holds:
    \begin{enumerate}
        \item $mn>0$.
        \item $mn<0$, $\gcd(|m|,|n|)=1$, and $|m+n|\ge 2$.
    \end{enumerate}
    Then there exists $X\in\GLL$ such that
    $$X^nAX^m=B.$$
\end{proposition}

\begin{proof}
    Since $A$ and $B$ have a common eigenvector, they are
    simultaneously upper triangularisable. Thus, there exists
    $S\in\GLL$ such that
    $$C=S^{-1}AS=
    \begin{bmatrix}
        c_1 & c_2\\
        0 & c_4
    \end{bmatrix},
    \qquad
    D=S^{-1}BS=
    \begin{bmatrix}
        d_1 & d_2\\
        0 & d_4
    \end{bmatrix}.$$
    Since $A,B$ are invertible, $c_1,c_4,d_1,d_4$ are nonzero.

    For $j\in\mb Z$ and $x,z\in\mb C^\ast$, define
    $$H_j(x,z)=
    \begin{cases}
        \dfrac{x^j-z^j}{x-z} & \text{if }x\ne z,\\[6pt]
        jx^{j-1} & \text{if }x=z.
    \end{cases}$$
    For
    $$Y=\begin{bmatrix}x&y\\0&z\end{bmatrix},$$
    we have
    $$Y^j=
    \begin{bmatrix}
        x^j & yH_j(x,z)\\
        0 & z^j
    \end{bmatrix}.$$
    Hence
    $$Y^nCY^m=
    \begin{bmatrix}
        c_1x^{n+m} & c_2x^nz^m+yK(x,z)\\
        0 & c_4z^{n+m}
    \end{bmatrix},$$
    where
    $$K(x,z)=c_1x^nH_m(x,z)+c_4z^mH_n(x,z).$$

    Put $s=n+m$. We will choose $x,z\ne0$ satisfying
    \begin{equation}\label{diagoal}
        x^s=\frac{d_1}{c_1},
    \qquad
    z^s=\frac{d_4}{c_4},
    \end{equation}
    such that $K(x,z)\ne0$.

    \begin{enumerate}
        \item Suppose $mn>0$. Replacing $X$ by $X^{-1}$
        if necessary, we may assume $m,n>0$.

        Fix a root $z_0$ of $z^s=d_4/c_4$. Since
        $$H_j(x,z)=\sum_{l=0}^{j-1}x^{j-1-l}z^l
        \qquad(j\ge1),$$
        the polynomial
        $$K(x,z_0)=c_1x^nH_m(x,z_0)+c_4z_0^mH_n(x,z_0)$$
        has degree $s-1$ and leading coefficient $c_1\ne0$.
        It cannot vanish at all $s$ distinct roots of
        $x^s=d_1/c_1$. Thus we can choose a root $x_0$
        such that $K(x_0,z_0)\ne0$.

        \item Suppose $mn<0$, $\gcd(|m|,|n|)=1$, and
        $|m+n|\ge2$. Replacing $X$ by $X^{-1}$ if necessary,
        we may assume $n>0>m$. Put $k=-m>0$, so that
        $$s=n-k,\qquad |s|\ge2,\qquad \gcd(n,|s|)=1.$$
        Since
        $$H_{-k}(x,z)=-x^{-k}z^{-k}H_k(x,z),$$
        we have
        $$K(x,z)=z^{-k}
        \bigl(c_4H_n(x,z)-c_1x^sH_k(x,z)\bigr).$$

        Fix $z\ne0$ with $z^s=d_4/c_4$, and choose $x$
        among the $|s|$ distinct roots of $x^s=d_1/c_1$.
        Using $(x-z)H_j(x,z)=x^j-z^j$, we obtain
        \begin{align*}
            (x-z)K(x,z)
            &=z^{-k}\bigl(c_4(x^n-z^n)
              -c_1x^s(x^k-z^k)\bigr)\\
            &=z^{-k}\bigl((c_4-c_1)x^n+d_1z^k-c_4z^n\bigr).
        \end{align*}

        If $c_1\ne c_4$, coprimality of $n$ and $|s|$
        implies that distinct roots of $x^s=d_1/c_1$
        have distinct $n$th powers. Hence at most one
        of these roots makes
        $$(c_4-c_1)x^n+d_1z^k-c_4z^n$$
        vanish. Since $|s|\ge2$, we can choose a root
        with $(x-z)K(x,z)\ne0$, and therefore $K(x,z)\ne0$.

        Suppose now that $c_1=c_4$. If $d_1\ne d_4$,
        the same identity gives
        $$(x-z)K(x,z)=d_1-d_4\ne0.$$
        Thus $K(x,z)\ne0$.

        If $d_1=d_4$, choose $x=z$. Both diagonal
        equations are then satisfied, and
        $$K(z,z)
        =c_1z^{-k}\bigl(nz^{n-1}-kz^{s+k-1}\bigr)
        =sc_1z^{s-1}\ne0.$$
    \end{enumerate}

    In either case, we have $x,z\ne0$ satisfying the diagonal
    equations \eqref{diagoal} and $K(x,z)\ne0$. Set
    $$y=\frac{d_2-c_2x^nz^m}{K(x,z)}.$$
    Then $Y^nCY^m=D$, and $Y$ is invertible. Finally,
    $X=SYS^{-1}$ satisfies
    $$X^nAX^m=S(Y^nCY^m)S^{-1}=B.$$
\end{proof}

\begin{lemma}\label{L1}
    Let $(A,B)$ and $(C,D)$ be pairs of matrices in $\mathrm{SL}_2(\mathbb C)$. If $(A,B)$ is irreducible and
$$\tr A=\tr C,\qquad
\tr B=\tr D,\qquad
\tr(AB)=\tr(CD),$$
then the pairs $(A,B)$ and $(C,D)$ are simultaneously conjugate. That is, there exists $S\in\mathrm{GL}_2(\mathbb C)$ such that
$$SCS^{-1}=A,\qquad SDS^{-1}=B.$$
\end{lemma}

\begin{proof}
    Let $F_2=\langle x,y\rangle$ be the free group on
    two generators. Define representations
    $$\rho,\sigma:F_2\to \SLL$$
    by
    $$\rho(x)=A,\qquad \rho(y)=B,\qquad
      \sigma(x)=C,\qquad \sigma(y)=D.$$

    By the trace generation proposition in
    \cite[\S 2.2, p.~582]{L99}, for every word $u\in F_2$
    there exists a polynomial $P_u\in\mathbb Z[t_1,t_2,t_3]$
    such that
    \begin{align*}
        \tr (\rho(u))
        &=P_u\left(\tr A,\tr B,
                    \tr (AB)\right),\\
        \tr (\sigma(u))
        &=P_u\bigl(\tr C,\tr D,
                    \tr (CD)\bigr).
    \end{align*}
    The assumed trace equalities therefore imply
    $$\tr (\rho(u))
      =\tr (\sigma(u))
      \qquad\text{for every }u\in F_2.$$
    Thus $\rho$ and $\sigma$ have the same character.

    Since $(A,B)$ is irreducible, the representation
    $\rho$ is irreducible. By
    \cite[Proposition 1.5.2]{CS83}, $\rho$ and
    $\sigma$ are equivalent. Hence there exists
    $S\in\GLL$ such that
    $$S\sigma(u)S^{-1}=\rho(u)
      \qquad\text{for every }u\in F_2.$$
    Taking $u=x$ and $u=y$ gives
    $$SCS^{-1}=A,\qquad SDS^{-1}=B,$$
    as required.
\end{proof}

  To study the equation $X^mAX^n=B$ on $\SLL$, we need expressions for powers of a matrix and their traces. If $Y\in\SLL$ and $\tr Y=t$, the Cayley--Hamilton theorem gives
    $$Y^{j+1}=tY^j-Y^{j-1}\qquad(j\ge 1).$$
    This recurrence is closely related to those of the Chebyshev polynomials. We use suitably normalised versions of these polynomials to express $Y^j$ in terms of $Y$ and $I$, and to reduce the required trace equations to equations in $t$.

    For subsequent use, we recall the classical Chebyshev polynomials of the first and second kinds, denoted by $T_j^{\mathrm{Ch}}$ and $U_j$, respectively. They are defined by the recurrence relations
$$\begin{aligned}
T_0^{\mathrm{Ch}}(x)&=1,\qquad T_1^{\mathrm{Ch}}(x)=x,\\
T_{j+1}^{\mathrm{Ch}}(x)&=2xT_j^{\mathrm{Ch}}(x)-T_{j-1}^{\mathrm{Ch}}(x),
\end{aligned}$$
and
$$\begin{aligned}
U_0(x)&=1,\qquad U_1(x)=2x,\\
U_{j+1}(x)&=2xU_j(x)-U_{j-1}(x).
\end{aligned}$$

Motivated by these polynomials, we define
$$f_0(t)=0,\qquad f_1(t)=1,\qquad
f_{j+1}(t)=tf_j(t)-f_{j-1}(t),$$
and
$$T_0(t)=2,\qquad T_1(t)=t,\qquad
T_{j+1}(t)=tT_j(t)-T_{j-1}(t),$$
for $j\geq 1$. These sequences are related to the classical Chebyshev polynomials by
$$f_j(t)=U_{j-1}\left(\frac{t}{2}\right), \qquad
T_j(t)=2T_j^{\mathrm{Ch}}\left(\frac{t}{2}\right).$$
Let $Y\in\mathrm{SL}_2(\mathbb C)$ with $\tr Y=t$. By the Cayley--Hamilton theorem,
$$Y^2-tY+I=0.$$
An induction on $j$ therefore gives
$$Y^j=f_j(t)Y-f_{j-1}(t)I
\qquad (j\geq 1),$$
and, consequently,
$$\tr(Y^j)=T_j(t)\qquad (j\geq 0).$$
Recurrence relations also show that $f_j$ is monic of degree $j-1$ for $j\geq 1$, while $T_j$ is monic of degree $j$ for $j\geq 1$.

For $U,V\in\mathrm{SL}_2(\mathbb C)$, another application of the Cayley--Hamilton theorem gives
$$U+U^{-1}=(\tr U)I.$$
Multiplying by $V$ and taking traces, we obtain
\begin{equation}
\label{2.1}
\tr(VU)+\tr(VU^{-1})
=\tr U\,\tr V.
%\tag{2.1}
\end{equation}

Next, let $m,n\geq 1$ and put $s=m+n$. For $1\leq j\leq s-1$, define
$$g_j(t)=f_j(t)f_{s-1}(t)-f_{j-1}(t)f_s(t).$$
Using the recurrence relation for $f_j$, we obtain
$$g_1=f_{s-1},\qquad g_2=f_{s-2},
\qquad g_{j+1}=tg_j-g_{j-1}.$$
Thus, $g_j$ and $f_{s-j}$ satisfy the same recurrence relation and initial conditions. Hence,
$$f_j(t)f_{s-1}(t)-f_{j-1}(t)f_s(t)=f_{s-j}(t) \qquad (1\leq j\leq s-1).$$
In particular, taking $j=m$ and $j=n$, respectively, gives
$$\begin{aligned}
f_mf_{s-1}-f_{m-1}f_s&=f_n,\\
f_nf_{s-1}-f_{n-1}f_s&=f_m.
\end{aligned}$$
Finally, the Chebyshev representation yields
$$f_j(2\cos\theta)
=\frac{\sin(j\theta)}{\sin\theta},
\qquad \sin\theta\neq 0.$$
$(\dagger)$Consequently, the $s-1$ distinct numbers
$$t_k=2\cos\left(\frac{k\pi}{s}\right),\qquad 1\leq k\leq s-1,$$
are roots of $f_s$. Since $f_s$ is monic of degree $s-1$, these are all its roots, and each root is simple.

	\begin{proposition}\label{prop: AB irr}
		 Suppose $m,n \geq 1$, $gcd(m,n) = 1$, and $m\neq n$. For every pair $A,B \in SL_2(\mathbb{C})$ having no common nonzero eigenvector, the equation
		$$X^nAX^m=B$$
		has a solution $X \in SL_2(\mathbb{C})$.
	\end{proposition}
	\begin{proof}
		 Let $s = m+n$, $a = {\rm tr }A$, $b = {\rm tr }B$, $c = {\rm tr }(AB)$. First, we will construct matrices $C,Y \in 
		SL_2(\mathbb{C})$ such that the following three trace equalities hold:
        \begin{enumerate}
            \item ${\rm tr }A={\rm tr }C$,
            \item ${\rm tr }B={\rm tr }(Y^nCY^m)$,
            \item $\tr AB=\tr (CY^nCY^m).$
        \end{enumerate}
        
	Let $\tr C = a, \tr Y = t, u = \tr (CY)$, and
		$D=Y^nCY^m$.
        We have
		$$\tr D= \tr (Y^nCY^m)=\tr (Y^sC)= \tr ((f_s(t)Y-f_{s-1}(t)I)C)=f_s(t)u-af_{s-1}(t),$$
        Using \eqref{2.1}, we can see that,
        $$\tr(CD)=tr(CY^nCY^m)=(f_n(t)u-af_{n-1}(t))(f_m(t)u-af_{m-1}(t))-T_{|n-m|}.$$
        Thus we get,
        \begin{equation}\label{2.2}
            \tr D=f_s(t)u-af_{s-1}(t),
        \end{equation}
        \begin{equation}\label{2.3}
            \tr(CD)=(f_n(t)u-af_{n-1}(t))(f_m(t)u-af_{m-1}(t))-T_{|n-m|}
        \end{equation}
		For each t, we define
$$u(t)=\frac{b+af_{s-1}(t)}{f_s(t)}.$$
		Substituting $u=u(t)$
in  \eqref{2.2} and \eqref{2.3} gives us $\tr (D)=b$ and  $$ R(t)=\tr(CD)=\frac{(bf_n(t)+af_m(t))(af_n(t)+bf_m(t))}{f_s(t)^2}-T_{|n-m|}(t)$$
respectively. Let $$S(t)=R(t)+T_{|n-m|}=\frac{(bf_n(t)+af_m(t))(af_n(t)+bf_m(t))}{f_s(t)^2}.$$
Also note  $S(t)=(f_n(t)u(t)-af_{n-1}(t))(f_m(t)u(t)-af_{m-1}(t)).$

	Note that $S(t)\to 0$ as $t \to \infty$ and $T_{|n-m|}$ is a monic polynomial of positive degree because $m\neq n$.
    %Hence $R(t)\approx -t^{|m-n|}$.
    In reduced form $R(t) = \frac{P(t)}{Q(t)}$, we therefore have $\deg P > \deg Q$. Since $\mathbb{C}$ is algebraically closed and $P/Q$ is in reduced form, there exists a root $t_0$ of the polynomial $P-cQ$, which cannot be a root of $Q$. Thus $R(t_0)=c$ is finite. 
    
   Poles of $u(t)$ can occur only at zeros of $f_s(t)$, and each  pole is simple. From $(\dagger)$ it is known that $t_k = 2cos(\frac{k\pi}{s}), 1 \leq k < s$ are precisely the $s-1$ zeros of $f_s(t)$. Since $\gcd(m,s)= 1$, we have $f_m(t_k)\ne 0$; similarly $f_n(t_k)\ne 0$

   Thus we have
   \begin{equation}
       \begin{split}
          S(t)&=(f_n(t)u(t)-af_{n-1}(t))(f_m(t)u(t)-af_{m-1}(t))\\
          &=f_n(t)f_m(t)u(t)^2-\bigg(af_n(t)f_{m-1}(t)+af_{n-1}(t)f_m(t)\bigg)u(t)+a^2f_{n-1}(t)f_{m-1}(t) 
       \end{split}
   \end{equation}
 So, if $t_k$ is a pole of $u(t)$, $S(t)$ has a double pole at $t_k$ as $f_n(t_k)f_m(t_k)\ne 0$. Hence $R(t)=S(t)-T_{|n-m|}$ has the same pole as $S(t)$ as $T_{|n-m|}$ is polynomial. Thus every pole of $u(t)$ is a pole of $R(t)$. So, as $R(t)$ is  finite at $t_0$, it follows that $u(t_0)$ is finite. 

    By definition of $u(t)$, we have $f_s(t_0)u(t_0)-af_{s-1}(t_0)=b=\tr B$. Thus $\tr D=b=\tr B$. Also $R(t_0)=\tr CD=c=\tr AB.$

    Let $u_0=u(t_0)$.
 Then choose $z\ne 0$ such that $z+z^{-1}=-u_0$ and take 
 
 $$C= \begin{bmatrix}
     a & -1\\
     1 & 0
 \end{bmatrix},
	Y= \begin{bmatrix}
     0 & -z\\
     z^{-1} & t_0
 \end{bmatrix}.$$
 
Clearly we have $\det C=1= \det Y$, $\tr C=a$, $\tr Y=t_0$, $\tr(CY)=u_0$.

Now from \cref{L1}
there exists $S\in GL_2(\mathbb{C})$ such that $SCS^{-1}=A$ and $SDS^{-1}=B$. Let $X=SYS^{-1}\in SL_2(\mathbb{C})$. 

Hence we have $$X^nAX^m=SY^nS^{-1}ASY^mS^{-1}=SY^nCY^mS^{-1}=B.$$
	\end{proof}

\begin{remark}\label{remark irr}
    The same conclusion holds for nonzero integers $m,n$ satisfying
    $$mn<0,\qquad m+n\ne 0,\qquad \gcd(|m|,|n|)=1.$$
    Replacing $X$ by $X^{-1}$ if necessary, we may assume $n=p>0$ and $m=-q<0$. Put $s=p-q$ and extend the sequences by
    $$f_{-j}=-f_j,\qquad T_{-j}=T_j\qquad(j\ge 1).$$
    The recurrence relations and the Cayley-Hamilton identities then hold for all integer indices.

    Retain $a=\tr A$, $b=\tr B$, and $c=\tr(AB)$. For $D=Y^pCY^{-q}$, writing $\tr C=a$, $\tr Y=t$, and $u=\tr(CY)$, we obtain
    $$\tr D=f_su-af_{s-1},$$
    $$\tr(CD)=(f_pu-af_{p-1})(f_{-q}u-af_{-q-1})-T_{p+q}.$$
    Taking
    $$u(t)=\frac{b+af_{s-1}(t)}{f_s(t)}$$
    gives $\tr D=b$ and
    $$R(t)=\tr(CD)
    =\frac{(bf_p(t)-af_q(t))(af_p(t)-bf_q(t))}{f_s(t)^2}-T_{p+q}.$$

    Then, Since the rational term grows as $O(t^{2\min\{p,q\}})$ and $2\min\{p,q\}<p+q$, we have $R(t)\sim -t^{p+q}$ as $t\to\infty$, and hence, by the same argument as in the preceding proof, there exists $t_0\in\mathbb C$ such that $R(t_0)=c$.

    Every pole of $u$ is at a simple zero $t_k$ of $f_s$. Since
    $\gcd(p,|s|)=\gcd(q,|s|)=1$, we have $f_p(t_k)f_q(t_k)\ne 0$.
    Hence every pole of $u$ gives a double pole of $R$.
    Therefore $u$ is finite at $t_0$, allowing for removable singularities.
    When $|s|=1$, $f_s$ is constant and this conclusion is immediate.

    We now construct $C,Y\in\SLL$ with traces $a,t_0,u(t_0)$ exactly as in the preceding proof. Then $(C,Y^pCY^{-q})$ and $(A,B)$ have the same three trace invariants. By \cref{L1}, simultaneous conjugation gives $X\in\SLL$ satisfying
    $$X^pAX^{-q}=B.$$
\end{remark}

\begin{theorem}\label{thm:mn0}
    Let $A\in\GLL$ and let $m,n$ be nonzero integers.
    Put $d=\gcd(|m|,|n|)$. Suppose one of the following holds:
    \begin{enumerate}
        \item $mn>0$.
        \item $mn<0$ and $|m+n|\ge 2d$.
    \end{enumerate}
    Then the word map with a single constant
    $$wAv:\GLL\longrightarrow\GLL,\qquad
    (wAv)(X)=X^nAX^m,$$
    is surjective.
\end{theorem}

\begin{proof}
    The case $m=n$ follows from \cref{surjective}(2).

    We now assume $m\ne n$. By \cref{prop: d|m d|n},
    surjectivity of
    $$X\mapsto X^{n/d}AX^{m/d}$$
    implies surjectivity of $wAv$. Thus we may assume
    $\gcd(|m|,|n|)=1$. Under this reduction, the
    opposite-sign condition becomes $|m+n|\ge2$.

    Replacing $X$ by $X^{-1}$ if necessary, we may
    further assume $n>0$. Then either $m>0$, or
    $m<0$ and $|m+n|\ge2$. In particular, $m+n\ne0$.

    Let $B\in\GLL$ be arbitrary. If $A$ and $B$ have
    a common eigenvector, then
    \cref{prop:AB have common eigen} gives
    $B\in{\rm Im}(wAv)$.

    Otherwise, the pair $(A,B)$ is irreducible. Write
    $$A=aA',\qquad B=bB',$$
    where $A',B'\in\SLL$ and $a,b\in\mb C^\ast$
    satisfy
    $$a^2=\det A,\qquad b^2=\det B.$$
    It is easy to see that $(A',B')$ is also irreducible.
    By \cref{prop: AB irr} and its extension to opposite-sign exponents in \cref{remark irr}, there exists $Y\in\SLL$
    such that
    $$Y^nA'Y^m=B'.$$
    Since $m+n\ne0$, choose $c\in\mb C^\ast$ satisfying
    $$c^{m+n}=\frac{b}{a},$$
    and let $X=cY$. Then $X\in\GLL$ and
    $$X^nAX^m
    =(cY)^n(aA')(cY)^m
    =ac^{m+n}Y^nA'Y^m
    =bB'=B.$$
    Since $B$ was arbitrary, $wAv$ is surjective.
\end{proof}

\begin{corollary}
    Let $wAv$ be the word map with a single constant
    $A\in\GLL$, defined by words $w,v$ in the variables
    $x_1,\dots,x_k$. Let $n_i$ and $m_i$ denote the sums
    of exponents of $x_i$ in $w$ and $v$, respectively.
    Then $wAv$ is surjective if, for some $i$, one of
    the following holds:
    \begin{enumerate}
        \item $m_in_i>0$.
        \item $m_in_i<0$ and $|m_i+n_i|\ge2\gcd(|m_i|,|n_i|).$
    \end{enumerate}
\end{corollary}

\begin{proof}
    Fix an index $i$ satisfying one of the conditions.
    We have
    $$(wAv)(I,\dots,X_i,\dots,I)
    =w(I,\dots,X_i,\dots,I)Av(I,\dots,X_i,\dots,I)
    =X_i^{n_i}AX_i^{m_i}.$$
    By \cref{thm:mn0}, the map
    $$X_i\longmapsto X_i^{n_i}AX_i^{m_i}$$
    is surjective on $\GLL$. Thus the restriction
    obtained by fixing all other variables at the
    identity is surjective. Hence $wAv$ is surjective.
\end{proof}

    After reducing to coprime exponents, the remaining cases are $mn<0$ with $n+m=0$ or $|n+m|=1$. In the first case, the image lies in the conjugacy class of $A$, so the map is not surjective. For the latter case, replacing $X$ by $X^{-1}$ if necessary, we may assume $n+m=1$. The following family of examples shows that, for every integer $n\ge2$, there exists $A\in\GLL$ such that the map
    $$X\mapsto X^nAX^{-(n-1)}$$
    is not surjective.
\begin{example}\label{ex:consecutive exponents}
Let $n\ge2$ and put
$$r=\exp\left(\frac{\pi i}{2n-1}\right).$$
Then $r^{2n-1}=-1$ and $r\ne\pm1$. Consider
$$A=\begin{bmatrix}1&0\\0&r\end{bmatrix},
\qquad
B=\begin{bmatrix}r^2&1\\0&r\end{bmatrix}.$$
The matrices $A,B\in\GLL$ have a common eigenvector.
We show that $X^nAX^{-(n-1)}=B$ has no solution in $\GLL$.

Suppose that such a solution exists. Then
$X^nA=BX^{n-1}$, and taking determinants gives $\det X=r^2$.
Write
$$X=\begin{bmatrix}x&y\\w&z\end{bmatrix},
\qquad t=\tr X.$$
Recall that $(U_j)$ denotes the sequence of Chebyshev polynomials of the second kind. Then define
$$F_0(t)=0,\qquad
F_j(t)=r^{j-1}U_{j-1}\left(\frac{t}{2r}\right)
\quad (j\geq1).$$
These polynomials satisfy
$$F_0(t)=0,\qquad F_1(t)=1,\qquad
F_{j+1}(t)=tF_j(t)-r^2F_{j-1}(t).$$
By the Cayley--Hamilton theorem,
$$X^j=F_j(t)X-r^2F_{j-1}(t)I
\qquad (j\ge1).$$
Put $P=F_n(t)$, $Q=F_{n-1}(t)$, and $R=F_{n-2}(t)$.
Then
\begin{equation}\label{eq:consecutive-counterexample}
PXA-QBX=r^2(QA-RB).
\end{equation}

We first show that $w=0$. Suppose $w\ne0$.
Comparing lower-left entries gives $P=rQ$.
Here $Q\ne0$, since otherwise the recurrence would force $F_1(t)=0$.
Since $P=tQ-r^2R$, we have
$$r^2\frac{R}{Q}=t-r.$$
Comparing upper-right and lower-right entries in
\eqref{eq:consecutive-counterexample}, we get
$$z=r^2\frac{R}{Q}=t-r,
\qquad
(r-1)z=r^2\left(1-\frac{R}{Q}\right)=r^2+r-t.$$
Thus $t=2r$. But the recurrence gives
$F_j(2r)=jr^{j-1}$ for $j\ge1$, so
$$P-rQ=F_n(2r)-rF_{n-1}(2r)=r^{n-1}\ne0,$$
a contradiction. Hence $w=0$.

Now $X$ is upper triangular. Comparing diagonal entries in
$X^nA=BX^{n-1}$ gives $x=r^2$ and $z=1$. Thus
$$X=\begin{bmatrix}r^2&y\\0&1\end{bmatrix},
\qquad
X^j=\begin{bmatrix}
r^{2j}&y\displaystyle\frac{r^{2j}-1}{r^2-1}\\
0&1
\end{bmatrix}
\quad (j\ge1).$$
Comparing upper-right entries in $X^nA=BX^{n-1}$ now gives
$$
1=y\frac{r(r^{2n}-1)-r^2(r^{2n-2}-1)}{r^2-1}
=y\frac{r(r^{2n-1}+1)}{r+1}=0,
$$
a contradiction.
\end{example}
We obtain the following characterization of word map with single constant on $\GLL$.
\begin{theorem}\label{thm mn}
    Let $m,n\in\mb Z$ be not both zero, and let
    $d=\gcd(|m|,|n|)$. For $A\in\GLL$, define
    $$W_{nAm}:\GLL\to\GLL,\qquad X\mapsto X^nAX^m.$$
    Then $W_{nAm}$ is surjective for every $A\in\GLL$
    if and only if
    $$mn=0\qquad\text{or}\qquad |m+n|>d.$$
\end{theorem}
\begin{proof}
    If $mn=0$, surjectivity follows from the surjectivity
    of nonzero integer power maps on $\GLL$. If $|m+n|>d$,
    then either $mn>0$, or $mn<0$ and $|m+n|\ge2d$.
    In both cases, \cref{thm:mn0} gives surjectivity for every $A$.

    Conversely, suppose $mn\ne0$ and $|m+n|\le d$.
    By \cref{prop: d|m d|n}, the maps corresponding to
    $(m,n)$ and $(m/d,n/d)$ have the same image.
    We may therefore assume $d=1$, so that
    $$m+n\in\{-1,0,1\}.$$
    If $m+n=0$, the image is contained in the conjugacy
    class of $A$, and hence the map is not surjective.

    If $|m+n|=1$, replacing $X$ by $X^{-1}$ and
    transposing the equation if necessary reduces the
    assertion of surjectivity for every constant to the
    family
    $$X\mapsto X^rAX^{-(r-1)},\qquad r\ge2.$$
    By \cref{ex:consecutive exponents}, each such family
    contains a constant $A$ for which the map is not
    surjective. This proves the converse.
\end{proof}
 
 The following corollary gives a characterization for the map $X\mapsto X^nAX^m$ surjective for all $A\in\SLL$.

\begin{corollary}\label{thm:mn0 SL2}

    Let $m,n\in\mb Z$ be not both zero, and put
    $d=\gcd(|m|,|n|)$. For $A\in\SLL$, define
    $$W_{nAm}:\SLL\to\SLL,\qquad X\mapsto X^nAX^m.$$
    Then $W_{nAm}$ is surjective for every $A\in\SLL$
    if and only if $m+n$ is odd and
    $$mn=0\qquad\text{or}\qquad |m+n|>d.$$
\end{corollary}

\begin{proof}
    Suppose first that $m+n$ is odd and one of the two
    conditions holds. By \cref{thm mn},
    $W_{nAm}$ is surjective on $\GLL$ for every constant.
    Since $\gcd(2,m+n)=1$, \cref{prop 4.4} gives
    surjectivity on $\SLL$ for every $A\in\SLL$.

    Conversely, suppose $W_{nAm}$ is surjective on $\SLL$
    for every $A\in\SLL$. We first show that $m+n$ is odd.
    If $m+n=2r$, taking $A=I$ gives
    $$W_{nIm}(X)=X^{2r}=(X^r)^2.$$
    However, the matrix
    $\begin{bmatrix}-1&1\\0&-1\end{bmatrix}$
    is not a square in $\SLL$. Thus $m+n$ must be odd.

    In particular, $m+n\ne0$. For any $A\in\GLL$,
    write $A=aA'$ with $A'\in\SLL$. By the assumed
    surjectivity for $A'$ and \cref{lem: sur SL to GL},
    $W_{nAm}$ is surjective on $\GLL$. Hence it is
    surjective there for every constant. Applying
    \cref{thm mn}, we obtain
    $$mn=0\qquad\text{or}\qquad |m+n|>d.$$
\end{proof}
    \bibliographystyle{alpha}
	\bibliography{WM.bib}
\end{document}